\documentclass[11pt]{article}
\usepackage[T1]{fontenc}
\usepackage{lmodern,amsmath,amssymb,amsthm,booktabs,microtype,needspace}
\usepackage[a4paper,margin=27mm,top=24mm,bottom=24mm]{geometry}
\usepackage[hidelinks]{hyperref}
\hypersetup{pdftitle={Restricted connectivity below half valency in strongly regular graphs},pdfauthor={Guang Li}}
\newtheorem{theorem}{Theorem}[section]
\newtheorem{lemma}[theorem]{Lemma}
\newtheorem{proposition}[theorem]{Proposition}

\newcommand{\one}{\mathbf{1}}

\allowdisplaybreaks[2]
\title{The restricted connectivity of strongly regular graphs}
\author{Wenqian Zhang, Guang Li\\[3pt]
\small School of Mathematics and Statistics, Shandong University of Technology\\
\small Zibo, Shandong 255000, China\\
\small\href{mailto:zhangwq@pku.edu.cn, lig@sdut.edu.cn}{\texttt{zhangwq@pku.edu.cn, lig@sdut.edu.cn}}}
\date{}
\begin{document}
\maketitle
\begin{abstract}
 A non-complete graph $G$ is called a strongly regular graph with parameters
$(v,k,\lambda,\mu)$, if $G$ is $k$-regular of order $v$, 
and two distinct vertices have $\lambda$ or $\mu$ common neighbours depending on whether
they are adjacent or not. Clearly, the external neighbourhood of an edge in $G$  has $\xi=2k-\lambda-2$ vertices. Related to a question of Brouwer~\cite{brouwer95,brouwer96},
Cioab\u{a}, Kim and Koolen \cite{ckk} suggested that $\xi$ should be a lower
bound for every cut of $G$ leaving only non-singleton components when
$\lambda<\frac{k}{2}$. In this paper, we answer this question. We prove that if $\lambda<\frac{k}{2}$, then each such cut has size
at least $\xi-1$. Moreover, for any $L>0$ we construct infinitely many
examples attaining $\xi-1$ with $\lambda<\frac{k}{2}-\frac{L}{2}\sqrt{k}$.
\end{abstract}

\section{Introduction}

All graphs considered in this paper are finite, undirected and simple.  For a graph $G$, the vertex set and edge set of $G$ are denoted by $V(G)$ and $E(G)$, respectively. The {\em eigenvalues} of $G$ are the eigenvalues of its adjacency matrix. For a set $U\subseteq V(G)$, its open
external neighbourhood $N(U)$ consists of the vertices outside $U$ and
with a neighbour in $U$. Let $N[U]=U\cup N(U)$. We abbreviate
$N(\{x\})$ to $N(x)$. For an edge $e=xy$, let $N(e)=N(\{x,y\})$ and
$N[e]=N[\{x,y\}]$. For connected $G$, a \emph{restricted
cut} of $G$ is a set $S\subseteq V(G)$ such that $G-S$ has at least two non-singleton components. We write $\kappa_2(G)$ for the {\em restricted connectivity} of $G$, i.e., the minimum size
of its restricted cuts (if such cuts exist). If $G$ has no restricted cuts, let $\kappa_2(G)=\infty$. The restricted connectivity is also called
the $1$-extra vertex connectivity~\cite{ff}. Clearly,
an edge neighbourhood gives a restricted cut precisely when the
vertices outside $N[e]$ form a graph with non-singleton components.

 A non-complete graph $G$ is called a \emph{strongly regular graph} with parameters
$(v,k,\lambda,\mu)$, if $G$ is $k$-regular of order $v$, 
and two distinct vertices have $\lambda$ or $\mu$ common neighbours
according as they are adjacent or nonadjacent. The graph $G$ is \emph{primitive},
if both $G$ and its complement are connected. It is known that the strongly regular graph $G$ is primitive if and only if $G$ is not a regular complete multi-partite graph or its complement.

Let $G$ be a connected strongly regular graph  with parameters
$(v,k,\lambda,\mu)$. Brouwer and Mesner ~\cite{bm} proved that the vertex connectivity of $G$ equals $k$, and each cut of size $k$ is exactly the neighbourhood of a vertex. What happens for a cut $S$ if $G-S$ has only non-singleton components? The smallest possible component is then an edge. Counting the neighbours of its endpoints
gives a natural candidate for the minimum size of such a cut. Let $xy$ be an edge of $G$.
The union $N(x)\cup N(y)$ has $2k-\lambda$ vertices, including $x$
and $y$. Consequently
\begin{equation}\label{eq:xi}
              |N(e)|=\xi,\qquad \xi=2k-\lambda-2.
\end{equation}

Brouwer~\cite[Problem~(4)]{brouwer95,brouwer96} asked whether a disconnecting set of $G$ containing no entire open
neighbourhood of a vertex must have size at least $\xi$. Such a cut is naturally a restricted cut. Cioab\u{a}, Kim and Koolen~\cite{ckk} studied the restricted-cut version and gave
infinite  families of counterexamples, including triangular and symplectic
graphs.  They~\cite[\S11]{ckk} suggested that Brouwer's bound should hold whenever
$\lambda<\frac{k}{2}$. The same prediction is recorded in Theorem~1.1.13 of~\cite{bsp}. Cioab\u{a}, Koolen and Li~\cite[Theorem~2.1]{ckl} proved
$\kappa_2(G)=\xi$ when $\max\{\lambda,\mu\}\le \frac{k}{4}$. Note that $G$ has restricted cuts if $\lambda<\frac{k}{2}$ (see Lemma \ref{lem:cut-exists} of the present paper). Our first result improves the result of Cioab\u{a}, Koolen and Li~\cite{ckl} as follows.

\begin{theorem}\label{thm:both half}
Let $G$ be a primitive strongly regular graph with parameters $(v,k,\lambda,\mu)$, where $k\geq3$.
If $\max\left\{\lambda,\mu\right\}<\frac{k}{2}$, then $\kappa_2(G)=\xi$.
\end{theorem}

If we only require $\lambda<\frac{k}{2}$, we can obtain the following result.

\begin{theorem}\label{thm:uniform}
Let $G$ be a primitive strongly regular graph with parameters $(v,k,\lambda,\mu)$, where $k\geq3$.
If $\lambda<\frac{k}{2}$, then
\[
                            \kappa_2(G)\ge \xi-1.
\]
Moreover, if $S$ is a restricted cut with $|S|=\xi-1$, then
 $S$ must be the set of external neighbors of some induced path of order $3$ in $G-S$.
\end{theorem}

The following result tells us that Theorem \ref{thm:uniform} can not be improved in general. This also gives a negative answer to the question of Cioab\u{a}, Kim and Koolen~\cite{ckk}.

\begin{theorem}\label{thm:half}
For any $L>0$, there are  infinitely many values of $k$, such that there are primitive strongly
regular graphs $G$ with parameters $(v,k,\lambda,\mu)$ satisfying $\lambda<\frac{k}{2}-\frac{L}{2}\sqrt{k}$. Moreover, there is a cut $S$ with $|S|=\xi-1$ such that $G-S$ has only non-singleton components. Consequently, $\kappa_2(G)=\xi-1$.
\end{theorem}

The rest of the paper is organized as follows. In Section 2, we include some elementary facts and give some lemmas on strongly regular graphs. In Section 3, we give the proofs of Theorems \ref{thm:both half} and \ref{thm:uniform}. The proof of Theorem \ref{thm:half} is given in Section 4.

\section{Some facts and lemmas on strongly regular graphs}\label{sec:pre}

Let $G$ be a primitive strongly regular graph with parameters $(v,k,\lambda,\mu)$, where $k\geq3$. Then
$0<\mu<k$ and $k-\lambda-1>0$.
For a vertex $x$, by counting edges between $N(x)$ and $V(G)\setminus N[x]$ in two ways, we have 
\begin{equation}\label{eq:val}
                 \mu(v-k-1)=k(k-\lambda-1).
\end{equation}
For an edge $e=xy$ write $D_e=V(G)\setminus N[\{x,y\}]$. By
\eqref{eq:xi} and \eqref{eq:val},
\begin{equation}\label{eq:res}
 |D_e|=v-2k+\lambda
       =\frac{(k-\lambda-1)(k-\mu)}{\mu}>0.
\end{equation}
Let $A$ be the adjacency matrix of $G$, $I$ the identity and $J$ the all-ones
matrix. Then 
$$A^2=(k-\mu)I+(\lambda-\mu)A+\mu J.$$
 On
$\one^\perp$ the distinct eigenvalues of $A$ are $r$ and $-m$, with $r,m>0$.
Using the parameters and trace
identities, we can see 
\begin{align}
 rm&=k-\mu=:M, &r-m&=\lambda-\mu,&
 (k-r)(k+m)&=v\mu,\label{eq:roots}\\
 g&=\frac{k+r(v-1)}{r+m},\label{eq:gram}
\end{align}
where $g$ is the multiplicity of $-m$. The standard absolute bound states that
 $$v\le \frac{g(g+3)}{2}$$
for $G$ (see~\cite[Proposition~1.3.14]{bsp}).
If eigenvalues $r,-m$ are not integers, they are conjugate quadratic
irrationals with the same multiplicity. Then $G$ is a conference graph with parameters $$(4t+1,2t,t-1,t)$$
 with some integer $t\geq2$.

The following classical spectral separator inequality is taken from Lemma 2.3 of \cite{ckk}.

\begin{lemma}(\cite{ckk})\label{separator inequ}
Let $S$ be a cut of $G$, and let $Q$ be a component of $G-S$.  Then
$$|S|\geq\frac{4\mu|Q|(v-|S|-|Q|)}{(\lambda-\mu)^{2}+4(k-\mu)}
=\frac{4\mu|Q|(v-|S|-|Q|)}{(r+m)^{2}}.$$
\end{lemma}

The following lemma will be used.

\begin{lemma}\label{lem:mom}
Let $F$ be a set of $j$ vertices inducing $e$ edges in $G$. Let $X=\cup_{u\in F}N(u)$.
 For every positive integer $i$,
\[
 i(i+1)|X|\ \ge\ 2ijk-j(j-1)\mu+2e(\mu-\lambda).
\]
\end{lemma}
\begin{proof}
For $x\in X$, let $d_x=|N(x)\cap F|$. By counting pairs $(u,x)$ with
$u\in F$ and $x\sim u$, we have
$\sum_{x\in X} d_x=jk$. 
The assumption on $X$ ensures that all $k$
choices of $x$ for each $u$ are counted.

Now count ordered triples $(u,x,w)$, where $u,w\in F$, $u\ne w$, and
$x\in X$ is adjacent to both. For each $x\in X$, there are $d_x$ choices for $u$ and
$d_x-1$ remaining choices for $w$. Of the $j(j-1)$ ordered pairs
$(u,w)$, exactly $2e$ are adjacent, each with $\lambda$ choices for
$x$. Each of the other $j(j-1)-2e$ pairs has $\mu$ choices for $x$.
Thus
\[
 \sum_{x\in X}d_x(d_x-1)
 =2e\lambda+[j(j-1)-2e]\mu
 =j(j-1)\mu-2e(\mu-\lambda).
\]
As $d_x$ is an integer, either $d_x\le i$ or $d_x\ge i+1$.
Hence, $(d_x-i)(d_x-i-1)\geq0$. Summing this nonnegative product gives
\begin{align*}
 0&\le \sum_{x\in X}\big[(d_x-i)(d_x-i-1)\big]\\
 &=\sum_{x\in X}\big[d_x(d_x-1)-2i d_x+i(i+1)\big]\\
  &=j(j-1)\mu-2e(\mu-\lambda)-2ijk+i(i+1)|X|.
\end{align*}
This completes the proof by moving the first three terms to the other side.
\end{proof}

The following result tells us that $G$ has restricted cuts when $\lambda<\frac{k}{2}$.

\begin{lemma}\label{lem:cut-exists}
If $\lambda<\frac{k}{2}$ holds in $G$, then $G$ has a restricted cut.
\end{lemma}
\begin{proof}
The lemma clearly holds if $G$ has an induced subgraph $2K_2$ (i.e., two independent edges). Suppose that $G$ has no induced $2K_2$. Then its complement
$H$ (as a strongly regular graph) has no induced 4-cycle. Equivalently, the common neighbours
of every nonadjacent pair in $H$ form a clique. Thus $H$ is a strongly regular
Terwilliger graph (see \cite{terwilligerbound}).

Write the parameters of $H$ as $(v',k',\lambda',\mu')$. Then $v'=v,k'=v-k-1,\lambda'=v-2k+\mu-2$ and $\mu'=v-2k+\lambda$. Note that $\mu'>0$ as $G$ is primitive.
Using $(v-k-1)\mu=k(k-\lambda-1)$ yields
\[
          \frac{k'}{\mu'}=\frac{k}{k-\mu}=\frac{k}{rm}.
\]
If $G$ is a conference graph, then $k=2\mu$, implying $\frac{k'}{\mu'}=2$. If $G$ is not a conference graph, then $r\ge1$ is an integer. 
Using $2\lambda<k$ and $\lambda=k-(r+1)m+r$ gives
\[
   \frac{k'}{\mu'}=\frac{k}{rm}<2+\frac2r\le4.
\]
We see $k'<4\mu'$ in either case. If $\mu'\ge2$, this contradicts $k'\ge50(\mu'-1)$, the bound for strongly regular
Terwilliger graphs (see
~\cite[Lemma~10]{terwilligerbound}).
Hence, we need only to consider $\mu'=1$. Then $k'<4$. Recall that the graph $H$ has
valency at least two. If $k'=2$, it is a 5-cycle as $\mu'=1$. It follows that $k=2$, a contradiction.
If $k'=3$, the neighbourhood of a vertex induces a $\lambda'$-regular
graph on three vertices. This $\lambda'$-regular
graph must have even degree, which is less than two as
$H$ is connected and non-complete. It follows that $\lambda'=0$. Recall $\mu'=1$ and $k'=3$. 
Using a similar formula as \eqref{eq:val} to $H$, we can obtain $v=10,k=6,\lambda=3$. This contradicts the condition $\lambda<\frac{k}{2}$.
\end{proof}

\section{Proofs of Theorems  \ref{thm:both half} and \ref{thm:uniform}}

Throughout this section, let $G$ be a primitive strongly regular graph with parameters $(v,k,\lambda,\mu)$, where $k\geq3$ and $\lambda<\frac{k}{2}$. Recall $\xi=2k-\lambda-2$. Set $s_{0}=\xi-1$.

\begin{lemma}\label{lem:small-separator}
Set $M=k-\mu$, $C=M-\lambda+3$, and $L=M^2-M-\lambda(k-2\mu)$.
If $C>0$ and $\kappa_{2}(G)\leq s_{0}$, then
\begin{equation}\label{eq:necessary-small-cut}
                     4CL\le s_{0}(r+m)^2 .
\end{equation}
\end{lemma}

\begin{proof} Recall the assumption $C>0$ and $\kappa_{2}(G)\leq s_{0}$.
Let $S$ be a restricted cut of $G$, such that $s=|S|\leq s_{0}$. $G-S$ has at least 2 non-singleton components as $S$ is restricted. For any non-singleton component $Q$ of
$G-S$, every neighbour of a vertex of $Q$ lies in $Q\cup S$.
 If $|Q|=2$, its vertices form an
edge and its $\xi$ external neighbours belong to $S$, contrary to
$s\le\xi-1$. Thus $|Q|\ge3$.

Suppose $Q$ is a clique of order $t\ge3$ and choose distinct
$x,y,z\in Q$. Each open neighbourhood $N(x),N(y),N(z)$ has size $k$.
Each of the three pairwise intersections has size $\lambda$, since
each pair of vertices is adjacent. Note that the triple intersection contains
the other $t-3$ vertices of $Q$. Using inclusion--exclusion we have
\[
 t+s\ \ge\ |N(x)\cup N(y)\cup N(z)|
       \ \ge\ 3k-3\lambda+(t-3).
\]
It follows that $s\ge3k-3\lambda-3=s_0+(k-2\lambda)>s_0$, a
contradiction. Hence, $Q$  contains two nonadjacent
vertices. We can find an induced path $xyz$ in $Q$. The neighbourhood intersections for the pairs $xy,yz,xz$
now have orders $\lambda,\lambda,\mu$, respectively. Using inclusion--exclusion we  have
\[
 |Q|+s\ge |N(x)\cup N(y)\cup N(z)|\ge 3k-2\lambda-\mu.
\]
Consequently, $|Q|\ge3k-2\lambda-\mu-(2k-\lambda-3)=C$.

Let $U$ be one non-singleton component and $W$ the union of all the others.
Write $a=|U|$ and $b=|W|$. So, $a+b=v-s$. Moreover, by the above we have $a,b\ge C$.  Thus,
\[
 ab-C(a+b-C)=(a-C)(b-C)\ge0.
\]
Since $C>0$ and $s\le s_0$, we get $ab\ge C(v-s_0-C)$. To express
the last factor in the parameters, observe that
$s_0+C=3k-2\lambda-\mu$. Using \eqref{eq:val}, we obtain
\begin{align*}
 \mu(v-s_0-C)
 &=\mu(k+1)+k(k-\lambda-1)-\mu(3k-2\lambda-\mu)\\
 &= k^2-2k\mu+\mu^2-k+\mu-\lambda k+2\lambda\mu\\
 &=(k-\mu)^2-(k-\mu)-\lambda(k-2\mu)=L.
\end{align*}
It follows that $4\mu ab\geq4\mu C(v-s_0-C)= 4CL$.
Using Lemma \ref{separator inequ}, we see $4CL\leq4\mu ab\le s(r+m)^2\leq s_{0}(r+m)^2$. 
\end{proof}

\begin{lemma}\label{lem:sparse}
If  $\mu\le \frac{k}{2}$ also holds, then $\kappa_{2}(G)\geq\xi$.
\end{lemma}
\begin{proof}
Suppose that there is a restricted cut $S$ with $|S|<\xi$. Then $|S|\le s_0=\xi-1=2k-\lambda-3$. Set
\[
 p=k-2\lambda,\qquad q=k-2\mu,\qquad h=k-\lambda-\mu .
\]
The hypotheses give $p\ge1$ and $q\ge0$. Since $2h=p+q>0$ and $h$
is an integer, we see $h\ge1$. In the notation of Lemma~\ref{lem:small-separator},
$M=k-\mu$ and $C=M-\lambda+3=h+3>0$. Its conclusion \eqref{eq:necessary-small-cut}
requires
\[
                   D:=4CL-s_0(r+m)^2\le0 .
\]
We will derive a contradiction by evaluating $D$.

As shown in
the proof of Lemma~\ref{lem:small-separator}, a non-singleton component consisting of an edge would require $\xi$ vertices in $S$, and a clique component of order
at least three would require at least $3k-3\lambda-3=s_0+p>s_0$ vertices in $S$.
Hence, each non-singleton component is non-complete. There is an induced path of order 3 in each of its non-singleton components.  Choose one such path in each of its two non-singleton components.
There are no edges between the paths. By eigenvalue interlacing (see \cite{haemers}), we must have $r\geq\sqrt{2}$.

To expand $D$, observe that $M-\mu=q$ and $M-\lambda=h$. It follows
from the definition of $L$ that
\[
 L=M^2-M-\lambda q
  =M^2-M-\lambda(M-\mu)
  =M(M-\lambda-1)+\lambda\mu=(h-1)M+\lambda\mu .
\]
Also $h-(\lambda-\mu)=p$ and $h+(\lambda-\mu)=q$. Multiplying these
two equalities gives $h^2-(\lambda-\mu)^2=pq$. Hence \eqref{eq:roots}
gives
\[
 (r+m)^2=(r-m)^2+4rm=(\lambda-\mu)^2+4M=h^2-pq+4M .
\]
Substituting into $D$, we obtain
\begin{align*}
 D&=4(h+3)\big[(h-1)M+\lambda\mu\big]-s_0(h^2-pq+4M)\\
  &=s_0pq+(4M-s_0)h^2+4M(2h-3-s_0)+4(h+3)\lambda\mu .
\end{align*}
The two coefficients involving $s_0$ are
\begin{align*}
 4M-s_0&=4(k-\mu)-(2k-\lambda-3)=\lambda+2q+3,\\
 2h-3-s_0&=2(k-\lambda-\mu)-3-(2k-\lambda-3)=-\lambda-2\mu .
\end{align*}
For the last two terms in $D$, noting
$M=q+\mu$, we have
\begin{align*}
 M(2h-3-s_0)+(h+3)\lambda\mu
  &=-\lambda M-2\mu M+h\lambda\mu+3\lambda\mu\\
  &=-\lambda q+h\lambda\mu+2\lambda\mu-2\mu M\\
  &=-\lambda q+h\lambda\mu-2\mu(M-\lambda)\\
  &=-\lambda q+h\mu(\lambda-2).
\end{align*}
It follows that
\[
 D=(s_0p-4\lambda)q+(\lambda+2q+3)h^2+4h\mu(\lambda-2).
\]
We have two cases to discuss as follows.

\medskip

$\mathbf{Case~1.} ~\lambda\ge2$.

\medskip

Then the last term of $D$ in the above formula is nonnegative. Since $k=2\lambda+p$, we have
$s_0=2k-\lambda-3=3\lambda+2p-3$. If $p\ge2$, then
\[
 s_0p-4\lambda=(3p-4)\lambda+p(2p-3)\ge0 .
\]
 Thus, the first term is nonnegative
as well. Clearly, the middle term is strictly positive as $h\ge1$ and
$\lambda+2q+3>0$. Hence $D>0$,  a contradiction.
If $p=1$, then $q=2h-1$, $s_0=3\lambda-1$ and
$s_0p-4\lambda=-(\lambda+1)$. Thus,
\begin{align*}
 D&\ge-(\lambda+1)(2h-1)+(\lambda+3)h^2\\
  &=(\lambda+1)(h^2-2h+1)+2h^2
    =(\lambda+1)(h-1)^2+2h^2>0
\end{align*}
as $h\geq1$, a contradiction.

\medskip

$\mathbf{Case~2.} ~\lambda\in\{0,1\}$.

\medskip

We need a lower bound on $M$ to deal with the negative term
$4h\mu(\lambda-2)$. We first show that $r\geq2$ is an integer. If $r$ is not an integral, then $G$ is a conference graph with parameters $(4t+1,2t,t-1,t)$ for some integer $t\geq2$. It follows that
$\mu=\lambda+1$, $k=2\mu\le4$ and $M=k-\mu=k/2$.
By \eqref{eq:roots}, $r=(\sqrt{1+2k}-1)/2$, i.e., the positive root of
$x^2+x-k/2=0$. Since $1+2k\le9$,
this gives $r\le1$, contrary to $r\ge\sqrt2$. Thus $r$ is an integer,
and $r\ge\sqrt2$ implies $r\ge2$.

Note that $\mu\ge1$ as $G$ is primitive. Then $\mu-\lambda\ge0$ in the present case.
From $r-m=\lambda-\mu$ and $rm=M$ we deduce
\[
 M=r(r+\mu-\lambda)\ge4+2(\mu-\lambda).
\]
Subtracting $\mu$ gives $q=M-\mu\ge\mu+4-2\lambda\ge\mu$.
Subtracting $\lambda$ instead gives
$h=M-\lambda\ge4-\lambda+2(\mu-\lambda)\ge4-\lambda$, implying $h\ge2(2-\lambda)$. Moreover
$p=q+2(\mu-\lambda)\ge q\ge\mu+4-2\lambda\ge3$.
It follows that 
$$s_0p-4\lambda=(3p-4)\lambda+p(2p-3)>0.$$
 Finally,
we have $2qh\ge4\mu(2-\lambda)$ using $q\ge\mu$ and $h\ge2(2-\lambda)$.
Splitting the middle term of $D$ into $(\lambda+3)h^2$ and $2qh^2$,
we have
\[
 D=\underbrace{(s_0p-4\lambda)q}_{\ge0}
     +\underbrace{(\lambda+3)h^2}_{>0}
     +\underbrace{h\big[2qh-4\mu(2-\lambda)\big]}_{\ge0}>0 ,
\]
a contradiction. Hence, no restricted cut has size less than $\xi$.
\end{proof}

\begin{proof}[Proof of Theorem~\ref{thm:both half}]
Recall $\max\left\{\lambda,\mu\right\}<\frac{k}{2}$. By Lemma~\ref{lem:cut-exists}, $G$ has  restricted cuts.
By Lemma~\ref{lem:sparse}, we have $\kappa_{2}(G)\geq\xi$.
Now fix an arbitrary
edge $e=xy$. By \eqref{eq:res}, $D_e$ is nonempty. Every $w\in D_e$
is not adjacent to $x,y$. Thus, $w$ has exactly $\mu$ neighbours in $N(x)$
and exactly $\mu$ in $N(y)$. So, $w$ has  at most $2\mu$ neighbours in
$N(x)\cup N(y)=N[e]$. Hence, $w$ has  at least $k-2\mu>0$ neighbours
 in $D_e$. Thus $G[D_e]$ has no isolated vertices. Thus, 
$G-N(e)$ has only non-singleton components. Thus, $N(e)$ is a restricted cut of size $\xi$. Consequently, $\kappa_{2}(G)=\xi$.
\end{proof}

\begin{proof}[Proof of Theorem~\ref{thm:uniform}]
Recall $\lambda<\frac{k}{2}$. Let $S$ be a restricted cut of $G$. Set $s=|S|$ and $s_0=\xi-1=2k-\lambda-3$. It suffices to show that 
if $s\le s_0$, then $s=s_0$ and
 $S$ is the set of external neighbors of some induced path of order $3$ in $G-S$.
Thus, suppose that $s\le s_0$ in the following discussion.

If $\mu\le \frac{k}{2}$, then $s\ge\xi>s_{0}$ 
 by Lemma~\ref{lem:sparse}, a contradiction. Hence we have $\mu> \frac{k}{2}$. And then $\mu>\lambda$.
If $G$ has non-integral eigenvalues, then $G$ is a conference graph with $\mu=\frac{k}{2}$ (see 
Section~\ref{sec:pre}). Thus $r,m$ are positive integers. Set
$\delta=\mu-\lambda$ and $d=2\mu-k$. From~\eqref{eq:roots} we have
$\delta=m-r$ and $k-\mu=rm$. Subtracting the latter identity from
$\mu$ gives $d=\mu-rm$. Consequently
\begin{equation}\label{eq:densepars}
 \mu=rm+d,\quad k=2rm+d,\quad
 \lambda=rm+d+r-m,\quad 1\le d<2(m-r).
\end{equation}
Indeed, substitution gives $k-2\lambda=2(m-r)-d>0$. In particular,
$m>r$.

A component of order 2 would be an edge, whose $\xi$ external neighbours
lie in $S$, contrary to $s<\xi$. Thus, every non-singleton component has at least
three vertices. In each of two distinct non-singleton components, take three vertices
inducing a connected subgraph. It induces
either a path or a cycle of order $3$, with largest eigenvalue $\sqrt{2}$ or $2$,
respectively. By eigenvalue interlacing, we have $r\geq\sqrt{2}$. Thus, $r\ge2$
as $r$ is an integer. We have the following two cases to consider.

\medskip

$\mathbf{Case ~1.}$ There is a non-singleton component of order 3.

\medskip

Let $T$ be a non-singleton component of order 3. Let $x,y,z$ be its vertices. If  $T$ is a triangle,  using inclusion--exclusion on
the three open neighbourhoods, we have  $|N(x)\cup N(y)\cup N(z)|=3k-3\lambda+\tau$, where $\tau=|N(x)\cap N(y)\cap N(z)|$.  Thus,
\[
 s\ge |N(T)|=3k-3\lambda+\tau-3
             \ge \xi+(k-2\lambda-1)\ge\xi ,
\]
a contradiction. 
Hence, $T$ must be an induced path $P=xyz$, where $xz$ is not an edge.

For $u\in N(y)$ write $R_y(u)=N(u)\setminus N[y]$.
By a simple calculation, we have 
\begin{equation}\label{eq:path-forward}
 |N(P)|=\xi-1+|R_y(z)\setminus R_y(x)|.
\end{equation}
Since $N(P)\subseteq S$ and $s\le \xi-1$, this yields $s=\xi-1$
and $S=N(P)$, as desired. It also gives $R_y(z)\subseteq R_y(x)$. Since both sets
have $k-1-\lambda$ elements, we obtain that $R_y(z)=R_y(x)$. 

\medskip

$\mathbf{Case ~2.}$ Each non-singleton component is of order at least 4.

\medskip

 Let $a$ be the order of a smallest non-singleton component, and let $b=v-s-a$
count the vertices of all the other components together. Then
$b\ge a\geq4$. 

In Lemma \ref{lem:mom}, if $F$ lies in a component $U$ of $G-S$, then $N(u)\subseteq U\cup S$
for every $u\in F$. This implies $X\subseteq U\cup S$. In particular, if $F$ induces a connected graph on 4
vertices, it contains $e\ge3$ edges.
Setting $j=4$ and $i=2$ gives $i(i+1)=6$, $2ij=16$, and $j(j-1)=12$.
Recall $\mu>\lambda$. Hence
\begin{equation}\label{eq:moment4}
 6(|U|+|S|)\ge 16k-12\mu+2e(\mu-\lambda)
   \ge16k-12\mu+6(\mu-\lambda)=16k-6\mu-6\lambda .
\end{equation}

In an arbitrary component of order $u\geq4$, we can find a connected induced subgraph of any prescribed order $j\le u$. The resulting induced subgraph has at
least $j-1$ edges. In particular, let $j=4$. By \eqref{eq:moment4}, we have
\[
 6(u+s)\ge16k-6\mu-6\lambda .
\]
Using $s\le2k-\lambda-3$, we see
\begin{equation}\label{eq:component-four}
 u\ge \frac{8k}{3}-\mu-\lambda-(2k-\lambda-3)
    = \frac{2k}{3}-\mu+3
    = \frac{rm-d}{3}+3 .
\end{equation}
We will combine this estimate with Lemma~\ref{separator inequ}, which
in the present notation gives
\begin{equation}\label{eq:upper-product}
                   4\mu ab\le s(r+m)^2\le s_0(r+m)^2 .
\end{equation}

\medskip

$\mathbf{Subcase ~2.1.}$ $r\geq5$.

\medskip

Since $d<2(m-r)$, \eqref{eq:component-four} implies
\[
 3(u-r-m) > rm-2(m-r)+9-3r-3m
             =(r-5)(m-1)+4>0.
\]
Thus $u>r+m$. So, $b\ge a>r+m$. Then $ab>(r+m)^2$.
Since $s_0=2k-\lambda-3<2k<4\mu$, we have $ab<(r+m)^2$ by
\eqref{eq:upper-product}. This is a contradiction.

\medskip

$\mathbf{Subcase ~2.2.}$ $r=3,4$.

\medskip

Set $B=(rm-d)/3$ and $D=v-2k+\lambda$. Since $d<2(m-r)$
and $r\ge3$, we have $rm-d>(r-2)m+2r>0$. In particular, $B>0$.
By~\eqref{eq:densepars},
$k-\lambda-1=(r+1)(m-1)$. Substitution in~\eqref{eq:res} gives
\[
        D=\frac{(r+1)(m-1)rm}{rm+d}.
\]
Equation~\eqref{eq:component-four} gives $a,b\ge B+3$, while
$a+b=v-s\ge v-s_0=D+3$. Therefore
\[
 ab\ge (B+3)(D-B).
\]
We will show that $4\mu(B+3)(D-B)>s_0(m+r)^2$,
contradicting~\eqref{eq:upper-product}. For the substitution, note that
\[
 \begin{aligned}
 3(B+3)&=rm-d+9,\\
 3\mu(D-B)
 &=3(r+1)(m-1)rm-(rm+d)(rm-d)\\
 &=rm\big[(2r+3)m-3(r+1)\big]+d^2,\\
 s_0&=(3r+1)m+d-r-3 .
 \end{aligned}
\]
We need to prove that the following formula is positive:
\[
 4(rm-d+9)\big\{rm[(2r+3)m-3(r+1)]+d^2\big\}
     -9[(3r+1)m+d-r-3](m+r)^2 .
\]
Here $rm-d+9>0$, and $(2r+3)m-3(r+1)>0$ since $m\ge r+1$.
Thus, dropping $d^2$ lowers this expression. Noting $2(m-r)>d$, replacing $d$ in both
remaining occurrences by $2(m-r)$ will decrease
the first term further and increases the quantity subtracted.
Set $x=m-r>0$. After these changes the expression becomes
\[
 \begin{cases}
  12(x+18)(x+3)(9x+15)-9(12x+24)(x+6)^2,&r=3,\\
  16(2x+25)(x+4)(11x+29)-9(15x+45)(x+8)^2,&r=4 .
 \end{cases}
\]
Multiplying out gives, for $r=3,4$, respectively,
\[
 \begin{aligned}
 &36(26x^2+87x+54)>0,\\
 &217x^3+4171x^2+17792x+20480>0 ,
 \end{aligned}
\]
as desired.

\medskip

$\mathbf{Subcase ~2.3.}$ $r=2$.

\medskip

 Equation~\eqref{eq:densepars} now gives
\[
 m\ge3,\quad 1\le d\le2m-5,\quad k=4m+d,\quad
 \mu=2m+d,\quad \lambda=m+d+2 .
\]
Since $k-\lambda-1=3(m-1)$, equations~\eqref{eq:val} and
\eqref{eq:gram} become
\begin{equation}\label{eq:r2trace-detail}
 v=1+k+\frac{3k(m-1)}{2m+d},\qquad
 g=\frac{k+2(v-1)}{m+2}
   =\frac{3k(k-2)}{(m+2)(2m+d)} .
\end{equation}
For the last equality, insert the expression for $v-1$ and use
$\mu+2(m-1)=4m+d-2=k-2$. Also,
\[
 9m-\frac{k^2}{\mu}
 =\frac{9m(2m+d)-(4m+d)^2}{2m+d}
 =\frac{(2m-d)(m+d)}{2m+d}>0 .
\]
Hence $g<3k^2/((m+2)\mu)<27m/(m+2)<27$.
As $g$ is an integer, the absolute bound gives
$$v\le26(26+3)/2=377.$$
 Moreover $k>4m$ and
$2k-3\mu=2m-d>0$, so $k/\mu>3/2$. Substitution
in~\eqref{eq:r2trace-detail} gives
\[
 v>1+4m+\frac92(m-1)=\frac{17m-7}{2}.
\]
Combining the bounds gives $17m<761$, hence 
$$m\le44.$$

Now we give a direct but boring checking as $v\leq377$. Recall  $3\le m\le44$ and $1\le d\le2m-5$. There are
$\sum_{m=3}^{44}(2m-5)=1+3+\cdots+83=42^2=1764$ pairs $(m,d)$.
The following finite divisions generate precisely the first four columns
of the table. They use only prerequisites already proved for $v,g$.
\begin{enumerate}
\item For each pair form $k=4m+d$, $\mu=2m+d$. Divide
$3k(m-1)$ by $\mu$ and $3k(k-2)$ by $(m+2)\mu$.
Discard the pair if either division leaves a nonzero remainder.
\item If the two quotients are $u$ and $g$, set $v=1+k+u$.
Retain the pair if $1\le g<v-1$ and $2v\le g(g+3)$.
\end{enumerate}
For intermediate checks, the first division is exact for $111$ pairs.
They are counted by listing those divisors $2m+d$ of $6m(m-1)$
between $2m+1$ and $4m-5$, since $k=(2m+d)+2m$.
Of these pairs, $12$ also pass the second division, and all $12$
satisfy $1\le g<v-1$. The absolute bound removes exactly
$(m,d,v,g)=(36,48,361,24),(40,24,392,23),(40,50,400,24)$.
The corresponding upper bounds $g(g+3)/2$ are $324,299,324$.
The nine remaining rows satisfy necessary conditions. The calculation
applies to each row regardless of whether a graph with its parameters exists.
For the remaining columns we give the formula for each individual
entry. When $u$ is a component order and $2\le j\le u$, choose
a connected induced $j$-set in the component. All its neighbours
belong to the component or to $S$. Since $\delta>0$ and the set
spans at least $j-1$ edges, Lemma~\ref{lem:mom} implies
\[
 u\ge L(j,i):=
 \left\lceil
  \frac{2ijk-j(j-1)\mu+2(j-1)\delta}{i(i+1)}
 \right\rceil-s_0 \qquad(i=1,2,\ldots).
\]
First put $L_4=L(4,2)$. The table chooses a pair $(j,i)$ with
$j\le L_4$ in each row, so every component contains a connected
$j$-set. We may therefore apply the same formula a second time to get
$u\ge L=L(j,i)$. Hence $a,b\ge L$, which gives $ab\ge L^2$.
Also $(a-L)(b-L)\ge0$ implies
$ab\ge L(a+b-L)\ge L(v-s_0-L)$ since $L>0$. Subtracting the
right-hand side of~\eqref{eq:upper-product} from the resulting
lower bound for $4\mu ab$ gives the last column,
\[
       T=4\mu\max\{L^2,L(v-s_0-L)\}-s_0(m+2)^2 .
\]
\begin{center}
\begin{tabular}{rrrr|r|r|rrr|r}
\toprule
$m$&$d$&$v$&$g$&$s_0$&$L_4$&$j$&$i$&$L$&$T$\\
\midrule
8&8&76&19&59&6&4&2&6&436\\
10&10&96&20&75&7&4&2&7&960\\
11&8&105&20&80&8&4&2&8&2800\\
13&13&126&21&99&8&4&2&8&1437\\
16&8&154&21&115&11&4&2&11&12020\\
18&18&176&22&139&9&6&3&10&2720\\
25&10&243&22&180&17&4&2&17&56460\\
26&8&253&22&185&18&4&2&18&70960\\
28&28&276&23&219&13&9&5&14&5172\\
\bottomrule
\end{tabular}
\end{center}
For instance, in the last row $(k,\lambda,\mu,\delta)=(140,58,84,26)$.
The two numerators in $L(j,i)$ are
$16\cdot140-12\cdot84+6\cdot26=1388$ and
$90\cdot140-72\cdot84+16\cdot26=6968$. Thus
$L_4=\lceil1388/6\rceil-219=13$ and
$L=\lceil6968/30\rceil-219=14$. Here $v-s_0=57$, so
$T=336\cdot14\cdot43-219\cdot30^2=5172$.
In every row $T>0$, contradicting~\eqref{eq:upper-product}.
\end{proof}

\section{Proof of Theorem \ref{thm:half}}\label{sec:design}

In this section, we will construct the desired strongly regular graphs using design results. 
A {\em $2$-$(n,h,1)$ design} has $n$ points and blocks of $h$ points, with a
unique block through every pair of distinct points. Fix a point $b$.
The blocks through $b$, with $b$ removed, partition the other $n-1$
points into sets of size $h-1$. Thus $b$ lies on
$(n-1)/(h-1)=t-1$ blocks. Two distinct blocks meet in at most one point,
since two common points would determine both blocks. By counting incidences first by points and then by blocks, we see that there are exactly $n(t-1)/h$ blocks.

\begin{proposition}\label{prop:steiner}
Let $j\geq4, t=2^j,h\ge3$ and $n=(h-1)(t-1)+1$ be integers. Suppose that a
$2$-$(n,h,1)$ design exists. There are primitive strongly regular graphs $G$
with parameters $(v,k,\lambda,\mu)$, where
\begin{equation}\label{eq:steiner-parameters}
 v=nt,\qquad k=\frac{(n+1)t}{2}-1,\qquad
 \lambda=k-\frac{(h-1)t^2}{4}-1,\qquad
 \mu=\frac{(h-1)t^2}{4}+\frac t2.
\end{equation}
Moreover, there is a cut $S$ with $|S|=\xi-1$ such that $G-S$ has no singleton components. Consequently, $\kappa_2(G)=\xi-1$. 
\end{proposition}

\begin{proof} We will construct the desired graphs from a $2$-$(n,h,1)$ design. Recall that  each pair of distinct points are contained in a
unique block. Each point $b$ lies on
$(n-1)/(h-1)=t-1$ blocks. Two distinct blocks meet in at most one point. We will use the design
and Hadamard matrix construction of Goethals and
Seidel~\cite[Theorem~2.4]{GS}. We give the signs explicitly because
the cut will depend on their choices.

Let $\mathcal P$ be the point set of the design and let $\mathcal B$ be
its set of blocks. We write $b$ for a point and $L$ for a block. Thus
$L$ is an $h$-element subset of $\mathcal P$, and $b\in L$ means that
$L$ is one of the blocks through $b$. Replace each point $b$ by the set
$F_b=\{(b,a):a\in\mathbb F_2^j\}$ of new vertices, called the
\emph{fibre over $b$}. The coordinate $a$ is a binary vector of length
$j$, so $|F_b|=2^j=t$. Distinct fibres have different first coordinates $b$.
Their union is the vertex set $\mathcal P\times\mathbb F_2^j$ of the
graph $G$ to be constructed, of order $v=nt$.

Fix a point $b$ and write $\mathcal B(b)=\{L\in\mathcal B:b\in L\}$.
By the preceding count, we have $|\mathcal B(b)|=t-1$. Since there are
also $2^j-1=t-1$ nonzero vectors in $\mathbb F_2^j$, we can choose
a bijection
\[
 \eta_b:\mathcal B(b)\longrightarrow\mathbb F_2^j\setminus\{0\}.
\]
For $L\in\mathcal B(b)$, write $\eta_{bL}=\eta_b(L)$ for the vector
labelling $L$ at $b$, and choose a sign $\tau_{bL}\in\{+1,-1\}$ for
that incidence. These choices are made at each point separately. For
example, if $b$ and $b'$ are distinct points of the same block $L$,
the labels $\eta_{bL}$ and $\eta_{b'L}$ come from two different
bijections, and the signs $\tau_{bL}$ and $\tau_{b'L}$ may differ.
We shall specify some of these choices for the construction of $G$.

The real matrix $X$ has one row for each vertex $(b,a)$ and one column
for each block $L\in\mathcal B$. To fill the column of $L$ on the rows
of $F_b$, first check whether $b\in L$. If $b\notin L$, all entries on
these rows are zero. If $b\in L$, use the vector and sign attached to
$(b,L)$. In detail, let
\[
 X_{(b,a),L}=
 \begin{cases}
 \tau_{bL}(-1)^{a\cdot\eta_{bL}},& b\in L,\\
 0,& b\notin L.
 \end{cases}
\]
Here $a\cdot u=\sum_{i=1}^j a_i u_i$ is computed modulo $2$. Thus,
for $b\in L$, the entry equals $\tau_{bL}$ when $a\cdot\eta_{bL}=0$
and $-\tau_{bL}$ when $a\cdot\eta_{bL}=1$. In particular, the row
$(b,0)$ records the chosen incidence sign in every column $L$ through $b$.

For any $u\in\mathbb F_2^j$, summation over a fibre will use the identity
\[
 \sum_{a\in\mathbb F_2^j}(-1)^{a\cdot u}=
 \begin{cases}t,&u=0,\\0,&u\ne0.\end{cases}
\]
If $u=0$, each of the $t$ summands equals $1$. If $u\ne0$, choose $u_i=1$ for some
$1\leq i\leq j$. Let $e_i$ be the $i$-th unit vector. The map
$a\mapsto a+e_i$ partitions $\mathbb F_2^j$ into pairs, since applying
it twice returns $a$ and $a+e_i\ne a$. The two summands of each pair $a$ and $ a+e_{i}$ cancel, since
$(a+e_i)\cdot u=a\cdot u+1$ modulo 2.

Each block column $L$ has $ht$ nonzero entries of absolute value one, so
its squared sum is $ht$. Clearly, $\sum_{a\in\mathbb F_2^j}X_{(b,a),L}=0$ for each $b\in L$, since $\eta_{bL}\ne0$. It follows that the sum of column $L$ is zero. Recall that two distinct blocks have at most common point. Columns
for disjoint blocks have disjoint supports. If $L$ and $L'$ meet at
$b$, their inner product is
\[
 \tau_{bL}\tau_{bL'}\sum_{a\in\mathbb F_2^j}
              (-1)^{a\cdot(\eta_{bL}+\eta_{bL'})}=0,
\]
since the two vectors assigned at $b$ are distinct. Consequently,
$$X^{\mathsf T}X=htI$$ and 
$$X^{\mathsf T}\one=0.$$

Define the symmetric matrix $A$ by 
$$2I+2A-J=tI-XX^{\mathsf T},$$
where $J$ is the $v$-by-$v$ all-ones matrix. Each row of $X$ has $t-1$
nonzero entries, so $tI-XX^{\mathsf T}$ has diagonal $t-(t-1)=1$.
It follows that $A$ has diagonal zero. For two distinct rows $(b,a)$
and $(b,a')$ in the same fibre, the incidence signs cancel in the
inner product. As the incident blocks exhaust the nonzero vectors, this
inner product is
\[
 \sum_{\eta\ne0}(-1)^{(a+a')\cdot\eta}=0-1=-1 .
\]
Here the full sum vanishes because $a+a'\ne0$, and the omitted
term at $\eta=0$ is $1$. For distinct vertices $x,y$ the defining
identity gives 
$$A_{xy}=(1-(XX^{\mathsf T})_{xy})/2.$$
Clearly, $(XX^{\mathsf T})_{xy}=\pm1$ for distinct vertices $x,y$. Thus $A_{xy}=0$ or $1$. So, $A$ is an adjacency matrix of a simple graph. One can observe that vertices over
the same point are  adjacent. For vertices over distinct
points, there is a unique block through the two corresponding points. Thus, $A_{xy}=1$ if their entries (on the unique column) are opposite and
$A_{xy}=0$ otherwise. Therefore, we proved that $A$ is an adjacency
matrix and that every fibre is a clique.

Since $XX^{\mathsf T}\one=0$ and $J\one=v\one$, the  matrix
identity gives
\[
 2A\one=(v+t-2)\one.
\]
Recall $ k=\frac{(n+1)t}{2}-1 $.
On $\one^\perp$ we have 
$$2A=(t-2)I-XX^{\mathsf T}.$$
 Multiplying
$X^{\mathsf T}X=htI$ by $X$ on the left and $X^{\mathsf T}$ on the
right gives $(XX^{\mathsf T})^2=ht\,XX^{\mathsf T}$. The eigenvalues of $XX^{\mathsf T}$
are therefore in $\{0,ht\}$. The corresponding possibilities for
the eigenvalues of $A$ on $\one^\perp$ are
\[
 r=\frac{t-2}{2}=\frac t2-1,\qquad
 -m=\frac{t-2-ht}{2}=-\frac{(h-1)t}{2}-1 .
\]
Both values occur. Indeed, $X$ has $n(t-1)/h$ columns, which are linearly independent as $X^{\mathsf T}X=htI$.
They belong to $\one^\perp$ and satisfy $(XX^{\mathsf T})X=htX$.
Their number is strictly less than $nt-1$, since $n(t-1)/h\le nt-n$
and $n>1$. Thus $\one^\perp$ also contains a nonzero vector orthogonal
to all columns, on which $XX^{\mathsf T}$ is zero. Thus, $0,ht$ are eigenvalues of $XX^{\mathsf T}$.

The polynomial $T=(A-rI)(A+mI)$ vanishes on $\one^\perp$ because it
vanishes at both eigenvalues there. It acts by a scalar
on $\one$ because $A\one=k\one$. Thus, $T$ is a scalar multiple of $J$ as $T$ is symmetric. To find
that multiple, expand $T=A^2+(m-r)A-rmI$. The diagonal of $A^2$
equals $k$ and that of $A$ is zero, giving $T=(k-rm)J$.
For $x\ne y$, the entry $(A^2)_{xy}$ counts common neighbours. Its
value is $k-rm$ if $A_{xy}=0$, and $k-rm+r-m$ if $A_{xy}=1$.

To evaluate these two numbers, using $n=(h-1)t-h+2$ we have
\begin{align*}
 k&=\frac{(h-1)t^2-(h-3)t}{2}-1,\\
 rm&=\left(\frac{t}{2}-1\right)\left(\frac{(h-1)t}{2}+1\right)
     =\frac{(h-1)t^2}{4}-\frac{(h-2)t}{2}-1 .
\end{align*}
It follows that
\begin{align*}
 \mu&=k-rm=\frac{(h-1)t^2}{4}+\frac t2,\\
 \lambda&=\mu+r-m
     =\frac{(h-1)t^2}{4}-\frac{(h-3)t}{2}-2
     =k-\frac{(h-1)t^2}{4}-1 .
\end{align*}
These are the parameters in \eqref{eq:steiner-parameters}. In $G$,
every nonadjacent pair has a common neighbour because $\mu>0$.
For an edge $xy$ of $G$, the union $N(x)\cup N(y)$ includes $x,y$
and has size $2k-\lambda$. Hence the corresponding nonadjacent pair
in the complement has
\[
 v-2k+\lambda=\lambda-t+2
    =\frac{(h-1)t(t-2)}{4}=\frac{(n-h)t}{4}>0
\]
common neighbours, where $n-h=(h-1)(t-2)$. Hence, both $G$ and its complement are connected.
So, $G$ is primitive.

It remains to show $\kappa_{2}(G)=2k-\lambda-3$. To complete this, we need to choose the signs and labels as follows. Fix a block $D$ and three distinct points
$b_c,b_p,b_q$ of $D$. Let $c,p,q$ be the vertices with second
coordinate zero in the respective fibres. In each block $D'$ with $|D'\cap D|\geq 1$ ( $D'=D$ can happen here),
set the sign $\tau_{b'D'}=+1$ for any $b'\in D'$, except for $\tau_{b_cD}=-1$. For the  blocks disjoint from $D$, the signs
are arbitrary. Clearly, at coordinate zero the
signed entry on $D$ is the incidence sign itself. The entries of
$c,p,q$ are therefore $-1,+1,+1$ on their common block $D$, giving edges
$cp,cq$ and non-edge $pq$.

For any $b\notin D$, we will prove that if vertex $(b,a)$ is adjacent to $q$, then it is also adjacent to $c$ or $p$. In fact, the three blocks joining $b$ to $b_c,b_p,b_q$ are
pairwise distinct: any block containing two of those three points
equals $D$, which does not contain $b$. Fix linearly independent
$\alpha,\beta\in\mathbb F_2^j$. At $b$ assign the three distinct
nonzero vectors $\alpha,\beta,\alpha+\beta$, in this order, to the
three blocks, and extend this assignment to a bijection. Do this at
each $b\notin D$. None of the three joining blocks equals $D$, so
all their incidence signs are $+1$. On its joining block each of
$c,p,q$ has entry $+1$. Thus the indicators for adjacency of $(b,a)$
to $c,p,q$ are respectively $u,w,u+w$ in $\mathbb F_2$, where
$u=a\cdot\alpha$ and $w=a\cdot\beta$. If $u=0$, the last two
indicators agree. If $u=1$, the vertex is already adjacent to $c$. It follows
that any such vertex adjacent to $q$ also adjacent to $c$ or $p$.

It remains to check the fibres over $D$. Consider a vertex outside
$\{p,c,q\}$ in these fibres. If it lies over $b_c$, it is adjacent to $c$ by
the clique rule. In any other fibre over $D$, a vertex not adjacent to $c$
must have entry $-1$ on $D$, agreeing with that of $c$. Then it is adjacent to 
both $p$ and $q$ who have entry $+1$ on $D$. Hence, each vertex from fibres 
over $D$ outside the path is adjacent to $c$, or adjacent to both $p$ and $q$.

Write $P=\{p,c,q\}$. The edge $cp$ has $\xi=2k-\lambda-2$ external
neighbours, one of which is $q$. When we enlarge this edge to $P$,
the vertex $q$ leaves its external neighbourhood. By the above two paragraphs, every other 
 neighbour  of $q$ is adjacent to $c$ or $p$.  Thus
\[
 N(P)=N(\{c,p\})\setminus\{q\},\qquad |N(P)|=\xi-1 .
\]
Outside the fibres of $D$ a vertex has no neighbor in $P$ exactly when
$u=w=0$. Since the map $a\mapsto(a\cdot\alpha,a\cdot\beta)$ has rank two
by independence of $\alpha,\beta$, its kernel has $2^{j-2}=t/4$
elements. Consequently, $G-N(P)$ consists of the path component $P$ and
exactly $(n-h)t/4$ other vertices. Each of the $n-h>0$ exterior
fibres supplies $t/4\ge2$ of these vertices, all mutually adjacent
within that fibre. Thus, $N(P)$ is a cut such that $G-N(P)$ has no singleton components.  This implies that $\kappa_{2}(G)\leq\xi-1$.

Substitute the value of $k$ in
\eqref{eq:steiner-parameters}. It gives
\[
 k-2\lambda
 =\frac{(h-1)t^2}{2}+2-k
 =\frac{(h-3)t}{2}+3\ge3 .
\]
Thus, $\lambda<\frac{k}{2}$. By Theorem~\ref{thm:uniform}, we have $\kappa_{2}(G)\geq\xi-1$. Consequently, $\kappa_{2}(G)=\xi-1$.

\end{proof}

\begin{proof}[Proof of Theorem~\ref{thm:half}]
Fix an odd integer $h\ge3$. Since $2$ is invertible modulo $h$, its
multiplicative order $e$ modulo $h$ is finite. That is, $2^{e}\equiv1\pmod h$. Take $t=2^{e i}$ for
positive integers $i$. These powers tend to infinity and satisfy
$t\equiv1\pmod h$. Writing $t-1=hu$ gives
$n-1=(h-1)(t-1)=h(h-1)u$. In particular
\[
 h-1\mid n-1,\qquad h(h-1)\mid n(n-1).
\]
For fixed $h$, Wilson's existence theorem~\cite{Wilson} gives a
$2$-$(n,h,1)$ design for all sufficiently large $n$ satisfying these
two divisibilities. Thus, Proposition~\ref{prop:steiner} applies to every
sufficiently large $t$ in the chosen sequence ($j=ei$ here). The values of $n$ and $t$
both increase, so the orders $v=nt$, and hence the parameter tuples,
are pairwise distinct.

To compute the distance between $\lambda$ and $\frac{k}{2}$, insert
$n=(h-1)t-(h-2)$ in \eqref{eq:steiner-parameters}. This gives
\begin{align*}
 k&=\frac{(h-1)t^2-(h-3)t}{2}-1,\\
 k-2\lambda
   &=k-2\left(k-\frac{(h-1)t^2}{4}-1\right)
     =\frac{(h-1)t^2}{2}+2-k
     =\frac{(h-3)t}{2}+3>0 .
\end{align*}
Consequently, $k/t^2\to(h-1)/2$, whereas $(k-2\lambda)/t\to(h-3)/2$ for $t\rightarrow\infty$.
Clearly, $(k-2\lambda)/(2k)$ tends to zero. Thus, $\lambda/k=1/2-(k-2\lambda)/(2k)$ tends to $1/2$
from below. Note that
\[
 \frac{k-2\lambda}{\sqrt{k}}
 =\frac{(k-2\lambda)/t}{\sqrt{k/t^2}}
 \longrightarrow \frac{(h-3)/2}{\sqrt{(h-1)/2}}
 =\frac{h-3}{\sqrt{2(h-1)}} .
\]
Given $L>0$, choose one odd $h$ large enough that
$(h-3)/\sqrt{2(h-1)}>L$. Then $k-2\lambda>L\sqrt{k}$ for all sufficiently large $t$ in the
sequence. Rearrangement gives $\lambda<k/2-(L/2)\sqrt{k}$, as desired.
\end{proof}

\section*{Acknowledgements}

This work is supported by the National Natural Science Foundation of China (No.12301448, 12301449) and the Scientific Innovation Project for Young Scientists in Shandong Provincial Universities (No.2024KJG014).

\section*{Data availability}

No data were used for the research described in this article.

\section*{Declaration on the Use of AI}
We used the OpenAI Codex (GPT-6)  for  proofreading, calculation checking, grammar checking, and language polishing.  The authors take full
responsibility for the correctness and originality of the paper.

\end{document}